\documentclass[11pt]{amsart}
\usepackage[T1]{fontenc}
\usepackage{lmodern,amsmath,amssymb,amsthm}
\usepackage[margin=1.0in,vmargin=0.82in]{geometry}
\usepackage[hidelinks]{hyperref}
\newtheorem{theorem}{Theorem}[section]
\newtheorem{lemma}[theorem]{Lemma}
\newtheorem{corollary}[theorem]{Corollary}
\newtheorem{proposition}[theorem]{Proposition}
\theoremstyle{definition}
\newtheorem{definition}[theorem]{Definition}
\theoremstyle{remark}
\newtheorem{remark}[theorem]{Remark}
\newtheorem*{optimalityremark}{Remark}
\newcommand{\SOP}{\mathrm{SOP}}
\newcommand{\NSOP}{\mathrm{NSOP}}
\newcommand{\FFSOP}{\mathrm{FFSOP}}

\newcommand{\K}{\mathcal K}
\newcommand{\M}{\mathfrak U}
\newcommand{\qftp}{\operatorname{qftp}}
\newcommand{\rng}{\operatorname{rng}}
\title[Adler's NSOP theory with FFSOP]{Adler's NSOP Theory with FFSOP: A Self-Contained Exposition}
\author{Karim Khanaki}
\address{Department of Science, Arak University of Technology, Arak, Iran}
\address{School of Mathematics, Institute for Research in Fundamental Sciences (IPM), Tehran, Iran}
\email{khanaki@arakut.ac.ir}
\email{khanaki@ipm.ir}
\date{December 15, 2026}
\begin{document}
\begin{abstract}
Hanson asked whether a complete first-order theory can have the fully finitary strong order property while omitting the strict order property. An affirmative answer follows from a construction and a theorem announced by Hans Adler in 2008; the strictness of the implication is also recorded by Conant in 2015. We give a self-contained verification of Adler's example, using finite directed distance spaces, quantifier elimination, and iterated shortest-path amalgamation rather than elimination of hyperimaginaries. The verification includes quantifier elimination with optimal finite-radius bounds and an endpoint-symmetry lemma with an optimal chain length. Using Adler's observation that every $R_n$ is definable from $R_1$, we also show that the single-relation reduct does not eliminate quantifiers in its own language.
\end{abstract}
\maketitle

\section{The question and its historical context}
All theories and structures in this note are classical first-order theories and structures. We use $\SOP$ for the \emph{strict} order property, following Hanson \cite{Hanson} and Conant \cite[\S1.4]{Conant}. Here $\NSOP$ denotes the negation of the strict order property, not any of the properties $\mathrm{NSOP}_n$.\footnote{The unindexed acronym SOP is also used for the strong order property (denoted $\mathrm{SOP}_\omega$ in \cite[Remark 1.4.3]{Conant}); in Adler's terminology the strict order property is FFPOP.} Unless otherwise specified, definability allows parameters. Throughout, $\M$ denotes a sufficiently saturated monster model of the theory under discussion.

\begin{definition}
A complete theory $T$ has $\SOP$ if a formula $\psi(u,v)$ admits an infinite strictly descending chain of instances $\psi(\M,b_i)$. Equivalently, in a model of $T$ there is a definable strict partial order on a definable set of finite tuples with an infinite chain. A theory is $\NSOP$ if it does not have $\SOP$.

The theory $T$ has $\FFSOP$ (fully finitary strong order property)\footnote{Conant \cite[Definition 1.4.2]{Conant} uses the name ``fully finite strong order property''; the terminology ``fully finitary'' appears in \cite{ConantNeo}.} if some parameter-free formula $\varphi(x,y)$, where $x,y$ are finite tuples of the same length, satisfies the following conditions: in a model of $T$ there are tuples $(a_i)_{i<\omega}$ such that $\varphi(a_i,a_j)$ holds for every $i<j$, and for every integer $n\geq 2$,
\[
 T\models \neg\exists x_0\cdots x_{n-1}\,
 \bigwedge_{i=0}^{n-1}\varphi(x_i,x_{(i+1)\bmod n}).
\]
The variables in this sentence need not be distinct. Thus loops as well as all directed cycles are forbidden.
\end{definition}
The equivalence in the first paragraph follows by ordering instances of a formula by proper inclusion: the formula
\[
 \forall u\,(\psi(u,y)\to\psi(u,x))\ \land\
 \exists u\,(\psi(u,x)\land\neg\psi(u,y))
\]
defines reverse proper inclusion. Conversely, the strict upper cones of a strict partial order along an increasing chain form a strictly decreasing chain. Parameters in the order cause no difficulty: they may be included as fixed additional coordinates in the parameter tuple of the corresponding formula. An infinite chain may be taken in either orientation by reversing the order.

Compare Simon \cite[Definition 2.65 and Observation 2.66]{Simon}, who characterizes $\SOP$ via a definable preorder with an infinite strict chain, or a definable partial order with an infinite chain in $T^{\mathrm{eq}}$. For a preorder $Q(x,y)$, the relation $Q(x,y)\land\neg Q(y,x)$ is irreflexive and transitive and retains every strict chain of $Q$. Conversely, adjoining equality to a strict partial order yields a preorder with the same strict chains. Thus our formulation uses the strict part of a preorder on real tuples and requires no passage to imaginary sorts. Simon uses increasing chains of formula instances rather than descending ones; replacing the witnessing formula by its negation interchanges these conventions.

In particular $\SOP$ implies $\FFSOP$, by proper inclusion as above; see also Conant \cite[Definition 1.1 and Proposition 1.5]{ConantNotes}, where the notations $\mathrm{sOP}$ and $\SOP$ correspond to our $\SOP$ and $\FFSOP$, respectively. For completeness, suppose the strict order is given by $\rho(x,y;c)$ with parameters. If its domain is a definable subset, first conjoin membership of both arguments in that domain, so that the relation is irreflexive and transitive on the entire tuple space. Define
\begin{equation}\tag{G}\label{good-parameters}
\begin{aligned}
 G(z):={}&\forall u\,\neg\rho(u,u;z)\\
 &\land\ \forall u,v,t\,\bigl((\rho(u,v;z)\land\rho(v,t;z))\to\rho(u,t;z)\bigr),
\end{aligned}
\end{equation}
and put
\[
 \Phi((x,z),(y,w)):=G(z)\land z=w\land\rho(x,y;z).
\]
If $(a_i)_{i<\omega}$ is an increasing chain for $\rho(-,-;c)$, then $((a_i,c))_{i<\omega}$ is a forward chain for $\Phi$. In a putative finite $\Phi$-cycle, all parameter coordinates coincide with a single tuple satisfying $G$. Transitivity would then imply a loop in the corresponding strict order, contradicting irreflexivity. Thus $\Phi$ is a parameter-free witness to $\FFSOP$.

On 26 February 2021, Hanson \cite{Hanson} asked whether there exists an $\NSOP$ theory with $\FFSOP$. The answer follows from Adler's 2008 lecture \cite[slides 11--16]{Adler}. In Adler's terminology, POP means that a partial type (possibly in infinitely many variables) defines a strict partial order admitting an infinite chain; FFPOP is the special case witnessed by a single formula, and is precisely the strict order property. Thus $\SOP$ implies POP. Adler announced that POP is incompatible with elimination of hyperimaginaries and exhibited a theory with $\FFSOP$ that eliminates hyperimaginaries (slides 14--16). These statements imply the desired separation. Moreover, Conant \cite[Definition 1.4.2, Corollary 1.4.5, Fig.~1 and pp.~12--14]{Conant} defines the relevant strong order properties and explicitly records that the implication $\SOP\Rightarrow\FFSOP$ is strict (p.~14), without giving a construction there. His bibliography also lists Adler's unpublished 2008 note, \emph{Around the strong order property and mock simplicity}; we have not consulted that note.

Our purpose is expository. Adler's slides specify the relational class and its Fra\"iss\'e limit, state the obstruction to elimination of hyperimaginaries given by POP, announce the FFSOP example eliminating hyperimaginaries, and record $R_n=(R_1)^n$. The present note supplies a detailed shortest-path amalgamation proof, quantifier elimination with optimal quantitative bounds, a direct proof of $\NSOP$ by endpoint symmetry, and the failure of quantifier elimination in the single-relation reduct. The direct argument uses the general idea of iterated amalgamation visible in Adler's sketch, but does not invoke or prove elimination of hyperimaginaries. No priority claim is made for the example, the separation, or the supplementary observations.

\begin{theorem}[Adler; direct verification]
\label{main}
There exists a complete theory $T$ in a countable relational language which eliminates quantifiers, has $\FFSOP$, and is $\NSOP$. Moreover, $T$ is a definitional expansion of a theory $T_1$ in the language of a single binary relation. The theory $T_1$ has $\FFSOP$ and is $\NSOP$, but does not eliminate quantifiers in its own language.
\end{theorem}

\section{The class of directed distance spaces}
Put $D=\{0,1,2,\ldots\}\cup\{\infty\}$, with the usual order and addition extended by $r+\infty=\infty+r=\infty$. A directed distance space is a set $A$ equipped with a map $d:A^2\to D$ satisfying
\begin{align}
 d(x,y)=0&\quad\Longleftrightarrow\quad x=y,\label{dist1}\\
 d(x,z)&\leq d(x,y)+d(y,z),\label{dist2}\\
 x\ne y,\ d(x,y)<\infty&\quad\Longrightarrow\quad d(y,x)=\infty.\label{dist3}
\end{align}
No symmetry is assumed. Let $L=\{R_n:n\geq1\}$, with every $R_n$ binary. Associate to each directed distance space an $L$-structure by setting
\begin{equation}\label{interp}
 R_n(x,y)\quad\Longleftrightarrow\quad x\ne y\text{ and }d(x,y)\leq n.
\end{equation}
Conversely, the axioms
\begin{align*}
 R_n(x,y)&\to R_{n+1}(x,y),\\
 R_r(x,y)\land R_s(y,z)&\to R_{r+s}(x,z),\\
 &\neg R_n(x,x)
\end{align*}
(universally closed, for all positive integers $n,r,s$) recover exactly these distance spaces: for distinct $x,y$, take $d(x,y)$ to be the least $n$ with $R_n(x,y)$, or $\infty$ if there is none, and put $d(x,x)=0$. Weighted transitivity yields \eqref{dist2} and rules out finite distances in both directions between distinct points. Thus this is precisely Adler's class \cite[slide 15]{Adler}, in distance notation. Let $\K$ be its finite members. Embeddings are exactly isometric embeddings, including preservation of infinite distances.

\begin{remark}[Weighted digraph interpretation]
Every directed distance space is the shortest-path space of a weighted directed acyclic graph. Indeed, put an edge $x\to y$ of weight $d(x,y)$ whenever $x\ne y$ and $d(x,y)<\infty$. This graph has no directed cycle: a directed cycle would give, for one of its edges $x\to y$, a finite path from $y$ back to $x$, contrary to \eqref{dist3}. The triangle inequality says that $d(x,y)$ is no larger than the weight of any directed path from $x$ to $y$, while the edge $x\to y$ itself realizes this weight. Hence the shortest-path distance is exactly $d$. Conversely, shortest-path distance in any directed acyclic graph with positive integer edge weights (and value $\infty$ when no path exists) satisfies \eqref{dist1}--\eqref{dist3}. This is an equivalent graph-theoretic presentation of the same class, not an additional restriction.
\end{remark}

\begin{lemma}[Shortest-path amalgamation]\label{ap}
Suppose $A,B\in\K$ agree on a common subspace $C$ and $A\cap B=C$. There is a member of $\K$ on $A\cup B$ whose restrictions to $A,B$ are the original spaces. For $a\in A\setminus C$ and $b\in B\setminus C$ the amalgam has distance
\[
 d(a,b)=\min_{c\in C}\bigl(d_A(a,c)+d_B(c,b)\bigr),
\]
and the analogous formula with $A,B$ reversed. The minimum over an empty set is $\infty$; thus when $C=\varnothing$ all cross distances in both directions are infinite.
\end{lemma}
\begin{proof}
Form a directed weighted graph on $A\cup B$ by placing an edge of weight $d_A(u,v)$ (respectively $d_B(u,v)$) for each pair of distinct points of $A$ (respectively $B$) with finite distance. Common edges have identical weights. Give the union the shortest-path distance, with distance $\infty$ in the absence of a path and zero on the diagonal.

Any walk with endpoints in $A$ can be compressed into a walk in $A$ of no greater weight. Indeed, every excursion through $B\setminus C$ begins and ends in $C$. If these endpoints are distinct, the triangle inequality in $B$ supplies a single edge in $C$ of weight at most the excursion weight; if they coincide, erase the excursion. Thus no distance between distinct points of $A$ can be decreased, and its finite distances are already realized by edges. The same holds for $B$.

The union graph has no directed cycle. Otherwise a simple directed cycle exists. A cycle contained in a single side contradicts \eqref{dist2}--\eqref{dist3} there. A cycle using both $A\setminus C$ and $B\setminus C$ has at least two distinct vertices in $C$. Compress its excursions through $B\setminus C$ as above; the result is a nonempty closed directed walk in $A$, since it still visits a vertex of $A\setminus C$. Writing this walk as $v_0\to v_1\to\cdots\to v_k=v_0$, where $k\geq2$ and $v_0\ne v_1$, the triangle inequality in $A$ gives $d_A(v_1,v_0)<\infty$, whereas the first edge gives $d_A(v_0,v_1)<\infty$, contradicting \eqref{dist3}. Consequently the shortest-path distance satisfies \eqref{dist3}; positivity of edge weights and concatenation of paths give \eqref{dist1} and \eqref{dist2}.

Finally every path from $a\in A\setminus C$ to $b\in B\setminus C$ visits $C$. Splitting it at such a vertex $c$ gives a lower bound $d_A(a,c)+d_B(c,b)$ by preservation of distances on both sides. Conversely, if this sum is finite, concatenating the two corresponding edges realizes that weight. This gives the claimed formula and finishes the proof.
\end{proof}

There are countably many isomorphism types in $\K$: for each $n$ there are only countably many $n\times n$ matrices over $D$. Heredity is immediate and joint embedding follows from Lemma~\ref{ap} with $C=\varnothing$. The same lemma gives the amalgamation property for arbitrary embeddings, after renaming the spaces to identify their common embedded subspace and make their remaining points disjoint. Arbitrarily large spaces exist (for example, all off-diagonal distances infinite). By Fra\"iss\'e's theorem, in its countable-language version (see \cite{Fraisse,TentZiegler}), there is a countable homogeneous structure $M$ with age $\K$. We will use the following two properties of the Fra\"iss\'e limit $M$:
\begin{enumerate}
\item[\textup{(U)}] \textbf{Universality.} Every member of $\K$ embeds into $M$.
\item[\textup{(E)}] \textbf{Finite-extension property.} Whenever $A\subseteq B$ are members of $\K$, every embedding $f:A\to M$ extends to an embedding $g:B\to M$, so that $g|_A=f$.
\end{enumerate}
We refer to these properties by name and label in the subsequent arguments. Put $T=\operatorname{Th}(M)$. Every finite substructure of any model of $T$ belongs to $\K$, since the displayed universal axioms hold in $T$.

\section{Quantifier elimination}
The role of quantifier elimination is to reduce any definable strict partial order to a quantifier-free relation involving only finitely many distance predicates. This reduction is essential in Section~5: after sufficiently many shortest-path amalgamations, the two endpoint blocks become indistinguishable in every fixed finite-radius sublanguage. The full language is countable and $T$ is not $\omega$-categorical: by universality (U), ordered pairs with each positive integer forward distance realize distinct complete $2$-types. Homogeneity of the Fra\"iss\'e limit in this infinite language alone does not give quantifier elimination; we therefore prove the required finite-radius extension property explicitly.

For $N\geq1$ let $L_N=\{R_1,\ldots,R_N\}$ (with equality). Agreement of quantifier-free $L_N$-types means that corresponding distances at most $N$ are equal, while corresponding distances larger than $N$ are both larger than $N$; equality is also recorded.

\begin{lemma}[Finite-radius extension]\label{qe}
Suppose $\bar a,\bar a'$ are tuples of $M$ with the same quantifier-free $L_{2N}$-type. For every $b\in M$ there exists $b'\in M$ such that
\[
 \qftp_{L_N}(\bar a,b)=\qftp_{L_N}(\bar a',b').
\]
\end{lemma}
\begin{proof}
If $b$ equals a coordinate of $\bar a$, choose the corresponding coordinate of $\bar a'$; the conclusion is immediate. Otherwise put $A=\rng(\bar a)$ and $A'=\rng(\bar a')$, so $b\notin A$. The coordinate map $a\mapsto a'$ is a well-defined bijection. Add a fresh point $v$ to $A'$, keep all finite off-diagonal distances on $A'$ as weighted edges, and add edges $a'\to v$ of weight $d(a,b)$ when $d(a,b)\leq N$, and $v\to a'$ of weight $d(b,a)$ when $d(b,a)\leq N$. All added weights are positive. Take shortest-path distances in this graph. To verify that distances on $A'$ are not shortened, it suffices to consider a shortest path between two old vertices. Since all edge weights are positive, such a path can be chosen simple and therefore visits $v$ at most once.

Whenever a path enters and leaves $v$ in two consecutive edges, say $u'\to v\to w'$, the total weight $s$ is at most $2N$. The corresponding edges in $A\cup\{b\}$ imply $d(u,w)\leq s$. The endpoints must be distinct, since otherwise those edges would give finite distances in both directions between $u$ and $b$. By the $L_{2N}$-agreement, $d(u',w')=d(u,w)\leq s$. Thus the two edges may be replaced by an old edge without increasing weight. This proves preservation of distances on $A'$. It also excludes cycles through $v$. Indeed, a simple cycle through $v$ has a segment $u'\to v\to w'$. If $u'=w'$, the corresponding distances between $b$ and $u$ in both directions are finite, which is impossible. If $u'\ne w'$, the preceding compression argument replaces this segment by an old edge $u'\to w'$ of no greater weight, producing a directed cycle in the old graph on $A'$, again impossible. There were no old cycles to begin with. Thus the resulting distance space belongs to $\K$.

Every positive $L_N$-relation between $b$ and a point of $A$ is reproduced between $v$ and its corresponding point of $A'$, by the inserted edges. For the converse, suppose a new distance involving $v$ is at most $k\leq N$. A witnessing path uses only edges of weight at most $N$. Each old edge of such weight corresponds to an edge of exactly that weight in $A$, and each new edge corresponds to an edge involving $b$ of the same weight. Hence a path of the same weight exists in $A\cup\{b\}$, giving the corresponding distance at most $k$ there. This proves preservation of negative as well as positive relations. Equalities and the relations on the old points are preserved too.

Apply the finite-extension property (E) over $A'$ and let $b'$ be the image of $v$. This proves the lemma.
\end{proof}

\begin{optimalityremark}[Optimality of the bound]
The bound $2N$ in Lemma~\ref{qe} is optimal for $N\geq1$. Indeed, consider two directed two-point spaces with forward distances $2N$ and $2N+1$, respectively, and infinite backward distances. By universality (U), both occur in $M$, and their ordered pairs have the same quantifier-free $L_{2N-1}$-type. The former admits a finite extension by an intermediate point at distance $N$ from each endpoint in the appropriate direction (with all backward distances infinite). This extension belongs to $\K$ and, by the finite-extension property (E), embeds into $M$ over the original pair. The latter admits no such point, by the triangle inequality. Thus agreement in $L_{2N-1}$ does not suffice for the conclusion of the lemma.
\end{optimalityremark}

\begin{corollary}\label{QEc}
$T$ eliminates quantifiers.
\end{corollary}
\begin{proof}
For a quantifier-free $L_N$-formula $\theta(\bar x,z)$, Lemma~\ref{qe}, applied in both directions, shows that the truth of $\exists z\,\theta(\bar x,z)$ in $M$ is determined by the quantifier-free $L_{2N}$-type of $\bar x$. A finite relational language has only finitely many atomic formulas in a fixed finite tuple of variables, and hence finitely many possible complete quantifier-free patterns in those variables. Each pattern is given by a finite conjunction of literals. The disjunction of the realized patterns for which the existential formula is true is a quantifier-free formula equivalent to it in $M$, hence modulo $T$. Empty disjunctions or conjunctions may be read as falsity or truth. Induction on formulas, eliminating one existential quantifier at a time and using negation for universal quantifiers, proves the assertion. Parameters are handled by treating them as additional free variables.
\end{proof}

\begin{proposition}[Quantitative quantifier elimination]\label{quantitative-qe}
Let $N\geq1$ and $q\geq0$. Every $L_N$-formula of quantifier rank at most $q$ is equivalent modulo $T$ to a quantifier-free formula in $L_{2^qN}$. This bound is optimal: for each $N$ and $q$ there is a binary $L_N$-formula of quantifier rank exactly $q$ with no quantifier-free equivalent in $L_{2^qN-1}$, where $L_0$ denotes the language of equality alone.
\end{proposition}
\begin{proof}
For the upper bound, use structural induction on formulas. Atomic formulas have rank zero, and Boolean combinations of formulas do not increase the maximum radius required for their quantifier-free equivalents. If $\varphi(\bar x)=\exists z\,\psi(\bar x,z)$ has rank $r+1$, the induction hypothesis gives a quantifier-free equivalent of $\psi$ in $L_{2^rN}$. The argument of Corollary~\ref{QEc}, using Lemma~\ref{qe} with radius $2^rN$, eliminates the existential quantifier in $L_{2^{r+1}N}$. Universal quantifiers are handled by negation. This proves the upper bound (also for formulas with parameters, treating them as additional free variables).

For optimality, first observe that, for every $k\geq1$, modulo $T$,
\[
 R_{2k}(x,y)\ \longleftrightarrow\ \exists z\,(R_k(x,z)\land R_k(z,y)).
\]
The right-to-left implication is weighted transitivity. For the converse, take $a,b\in M$ with $d(a,b)\leq2k$ and $a\ne b$. Extend their two-point space by a fresh point $v$, setting $d(a,v)=d(v,b)=k$ and both reverse distances infinite, and retaining the original distance $d(a,b)$. All diagonal distances are zero. The only nontrivial triangle inequality with three distinct vertices and finite right-hand side is $d(a,b)\leq2k$. Thus this extension belongs to $\K$. By the finite-extension property (E), it embeds into $M$ over $\{a,b\}$, proving the equivalence in $M$ and hence modulo $T$.

Define $\varphi_0(x,y)=R_N(x,y)$ and, with fresh bound variables at each step,
\[
 \varphi_{j+1}(x,y)=\exists z\,(\varphi_j(x,z)\land\varphi_j(z,y)).
\]
The formula $\varphi_q$ has quantifier rank exactly $q$ and is equivalent to $R_{2^qN}(x,y)$ by the preceding equivalence. When $q=0$ the smaller comparison language is $L_{N-1}$ (equality alone if $N=1$). By universality (U), choose two ordered pairs in $M$ with forward distances $2^qN$ and $2^qN+1$, respectively, and infinite backward distances. They have the same quantifier-free $L_{2^qN-1}$-type, but $\varphi_q$ distinguishes them. This rules out a quantifier-free equivalent in that sublanguage and proves optimality.
\end{proof}

\paragraph{A first-order axiomatization.}
The universal axioms of Section~2 together with the following finite-radius extension scheme axiomatize $T$. For each $N\geq1$ and each labeled one-point extension $A\subseteq B=A\cup\{b\}$ in $\K$, let $\delta_{A,2N}(\bar x)$ and $\delta_{B,N}(\bar x,y)$ be the complete quantifier-free diagrams in the indicated finite sublanguages (one variable per element, including all equalities and inequalities). Include the sentence
\[
 \forall\bar x\,\bigl(\delta_{A,2N}(\bar x)\to
             \exists y\,\delta_{B,N}(\bar x,y)\bigr).
\]
Allow $A$ to be empty. Each diagram is a finite conjunction, so these are first-order sentences, even if some of the original distances are infinite. They hold in $M$ by universality (U) and Lemma~\ref{qe} (whose proof uses (E)). Conversely, suppose $X,Y$ satisfy the universal axioms and this scheme. If tuples in $X,Y$ agree in $L_{2N}$, a one-point extension in either model can be matched in the other in $L_N$: for a new point use the axiom for the induced finite subspace, and for an old point use the corresponding coordinate. Repeated coordinates are handled by the recorded equality pattern. By induction on quantifier rank, as in Proposition~\ref{quantitative-qe}, tuples agreeing in $L_{2^qN}$ satisfy the same $L_N$-formulas of rank at most $q$. Starting with the empty tuple shows that $X$ and $Y$ satisfy the same sentences. Since $M$ is one such model, the scheme axiomatizes $T$.

\section{A witness to FFSOP}
\begin{lemma}\label{ffsop}
$R_1(x,y)$ witnesses $\FFSOP$ in $T$.
\end{lemma}
\begin{proof}
For each $k\geq1$, the space on $\{a_0,\ldots,a_{k-1}\}$ given by $d(a_i,a_j)=1$ for $i<j$, $d(a_i,a_j)=\infty$ for $i>j$, and $d(a_i,a_i)=0$, belongs to $\K$. By universality (U), it embeds into $M$. By compactness there exists a sequence $(a_i)_{i<\omega}$ in a model of $T$ satisfying $R_1(a_i,a_j)$ whenever $i<j$. A directed $R_1$-cycle of length $n$ would imply $R_n(a,a)$ at its starting point by weighted transitivity, contradicting irreflexivity. Thus the same formula forbids all finite directed cycles.
\end{proof}

In particular, $T$ has $\mathrm{SOP}_n$ for every $n\geq3$, witnessed by the same relation. By the implications $\mathrm{SOP}_3\Rightarrow\mathrm{TP}_1\Rightarrow\mathrm{SOP}_1\Rightarrow\mathrm{TP}$ (see \cite[Fig.~1, p.~13]{Conant}, \cite[Theorem 1.4]{ConantNotes}), it is neither simple nor $\mathrm{NSOP}_1$. Here $\mathrm{SOP}_1$, $\mathrm{SOP}_2$ and $\mathrm{TP}_1$ have their usual tree-property meanings, distinct from the strict order property $\SOP$. For historical context, Mutchnik \cite{Mutchnik} proved the equivalence of $\mathrm{NSOP}_1$ and $\mathrm{NSOP}_2$, and Chernikov \cite{Chernikov} subsequently established, in a preprint, the equivalence of $\mathrm{SOP}_2$ and $\mathrm{SOP}_3$ at the level of complete first-order theories. Neither of these results is needed here.

The directed construction contrasts with the symmetric generalized Urysohn spaces: for a Urysohn monoid $\mathcal R$, Conant \cite[Theorem 5.1 and Corollary 5.2]{ConantNeo} rules out FSOP in $\operatorname{Th}(\mathcal U_{\mathcal R})$ by proving a cyclicity result for indiscernible sequences. Conant and Terry \cite{ConantTerry} likewise rule out FFSOP for the complete Urysohn sphere in continuous logic. Here the asymmetric axiom \eqref{dist3} permits a one-way $R_1$-chain and precludes directed cycles in conjunction with weighted transitivity, while the endpoint symmetry proved in the next section still rules out definable strict orders with infinite chains.

\section{A direct proof of NSOP}
The main observation is that a quantifier-free formula in $L_N$ cannot detect a chain of more than $N$ successive shortest-path amalgamations except through the common base $C$. Indeed, any path of weight at most $N$ joining the endpoint blocks must meet $C$. Since the two endpoints have identical distance profiles over $C$, the $L_N$-structure on them is symmetric under swapping the blocks. This symmetry will contradict the asymmetry of any proposed definable strict order.

\begin{lemma}[Endpoint symmetry]\label{end}
Let $C,A_0,A_1$ be pairwise disjoint finite sets with a directed distance structure on $C\cup A_0\cup A_1$. Suppose $C\cup A_0$ and $C\cup A_1$ are isometric by a map fixing $C$ and carrying a designated enumeration of $A_0$ to the corresponding enumeration of $A_1$. For $m>N\geq1$, one can construct a finite space on $C\cup B_0\cup\cdots\cup B_m$, with the $B_i$ pairwise disjoint and disjoint from $C$, and corresponding enumerations $\bar b_i$ of $B_i$, such that:
\begin{enumerate}
\item each consecutive pair over $C$ is a copy, with the given enumerations, of $C\cup A_0\cup A_1$;
\item swapping $B_0$ with $B_m$ by corresponding enumeration and fixing $C$ is an automorphism of the $L_N$-reduct of the induced substructure on $C\cup B_0\cup B_m$.
\end{enumerate}
\end{lemma}
\begin{proof}
If $A_0=\varnothing$, then also $A_1=\varnothing$ by the assumed isometry. Take every $B_i=\varnothing$ and keep the given structure on $C$; both conclusions are immediate. Otherwise, take $m$ copies of the given two-block space, identifying the right block of each copy with the left block of the next via the inverse of the given isometry $\iota:C\cup A_0\to C\cup A_1$, and identifying $C$ throughout. This identification preserves all directed distances on the shared subspace, since $\iota$ fixes $C$ and respects the enumerations. Successively amalgamate along $C\cup B_i$ by Lemma~\ref{ap}. All prescribed consecutive pieces remain isometrically embedded. Let $d$ be the resulting distance. It is the shortest-path distance in the graph consisting only of the original weighted edges from the consecutive pieces: by induction, each edge introduced in an intermediate amalgam has the weight of a shortest walk in the earlier graph, so replacing such edges by their witnessing walks leaves all shortest-path distances unchanged.

Every edge of this original graph not incident with $C$ stays in one block or joins two adjacent blocks. Each has weight at least one. Hence a path between $B_0$ and $B_m$ in either direction avoiding $C$ has weight at least $m>N$. For $u\in B_0$, $v\in B_m$ and $1\leq n\leq N$ we therefore have
\begin{equation}\label{endformula}
 d(u,v)\leq n\quad\Longleftrightarrow\quad
 \exists c\in C\;\bigl(d(u,c)+d(c,v)\leq n\bigr).
\end{equation}
Indeed, a path of weight at most $n$ must meet $C$, and its two segments bound the corresponding distances from above. The reverse implication follows from the triangle inequality. In the opposite direction, for $v\in B_m$ and $u\in B_0$ the same path argument gives
\begin{equation}\label{endformula-reverse}
 d(v,u)\leq n\quad\Longleftrightarrow\quad
 \exists c\in C\;\bigl(d(v,c)+d(c,u)\leq n\bigr).
\end{equation}
When $C$ is empty, both sides of each equivalence are false.

Let $\sigma$ be the indicated swap, fixing $C$. The copies have identical distance profiles over $C$, so for every $c\in C$ and every endpoint element $w$,
\[
 d(\sigma w,c)=d(w,c),\qquad d(c,\sigma w)=d(c,w).
\]
For $u\in B_0$, $v\in B_m$, and $1\leq n\leq N$, apply \eqref{endformula-reverse} to the swapped pair and then \eqref{endformula}:
\begin{align*}
 d(\sigma u,\sigma v)\leq n
 &\Longleftrightarrow \exists c\in C\;\bigl(d(\sigma u,c)+d(c,\sigma v)\leq n\bigr)\\
 &\Longleftrightarrow \exists c\in C\;\bigl(d(u,c)+d(c,v)\leq n\bigr)\\
 &\Longleftrightarrow d(u,v)\leq n.
\end{align*}
Applying this equivalence to the pair $(\sigma v,\sigma u)\in B_0\times B_m$ and using $\sigma^2=\mathrm{id}$ also gives $d(\sigma v,\sigma u)\leq n$ if and only if $d(v,u)\leq n$. Thus all cross-block relations $R_n$ with $n\leq N$ are preserved in both orientations. The internal distance matrices of $B_0$ and $B_m$ agree by construction. Relations involving $C$ and within either block are preserved as well. Since the blocks are disjoint, the swap also preserves equality. This proves (2).
\end{proof}

\begin{optimalityremark}[Optimality of the chain length]
The condition $m>N$ in Lemma~\ref{end} is optimal in general. Take $C=\varnothing$, $A_0=\{a\}$ and $A_1=\{b\}$ with $d(a,b)=1$ and $d(b,a)=\infty$. If $1\leq m\leq N$, any space satisfying condition (1) of the lemma must have singleton blocks $B_i=\{b_i\}$ with $d(b_i,b_{i+1})=1$ for $i<m$. The triangle inequality gives $d(b_0,b_m)\leq m$, and the points are distinct, so axiom~\eqref{dist3} gives $d(b_m,b_0)=\infty$. Consequently $R_m(b_0,b_m)$ holds whereas $R_m(b_m,b_0)$ does not. Since $R_m\in L_N$, swapping the endpoints cannot be an automorphism of the indicated $L_N$-reduct. This obstruction applies to any construction satisfying (1), not only the shortest-path amalgam.
\end{optimalityremark}

\begin{lemma}[Common coordinates of an indiscernible sequence]\label{common-coordinates}
Let $(\bar a_i)_{i<\omega}$ be an indiscernible sequence of finite tuples over a finite parameter tuple $\bar c$ in a model of $T$. Let $C$ be the set of entries of $\bar c$ together with the values of all positions constant throughout the sequence, and put $A_i=\rng(\bar a_i)\setminus C$. Then the $A_i$ are pairwise disjoint, no nonconstant coordinate belongs to $C$, and the coordinate maps induce isometries $C\cup A_i\to C\cup A_j$ fixing $C$.
\end{lemma}
\begin{proof}
Suppose $a_i^p=a_j^q$ for some $i<j$. By indiscernibility, this equality holds for every increasing pair of indices. Taking $i<j<k$ gives $a_j^q=a_k^q$ and $a_j^p=a_k^q$. The equality in position $q$ then holds for every pair of indices, so that position is constant. Equality of positions $p,q$ within one tuple holds within every tuple, again by indiscernibility. Thus both positions are constant and have the same value. This also handles a nonconstant coordinate purportedly equal to a constant coordinate, by choosing distinct indices. A position equal to a parameter is constant by indiscernibility over $\bar c$.

It follows that the $A_i$ are pairwise disjoint and consist exactly of the values in nonconstant positions. Equalities within each tuple are independent of $i$, so the coordinate correspondence is a well-defined bijection even when some entries repeat. Each element of $C$ is either a parameter or is represented by the same constant coordinate in every tuple. Indiscernibility therefore preserves all $R_n$ on the sets $C\cup A_i$ under these bijections, which is equivalent to preservation of distances, including infinite distances.
\end{proof}

\begin{proof}[Proof that $T$ is $\NSOP$]
Suppose that $\rho(\bar x,\bar y;\bar c)$ defines a strict partial order with an infinite chain in a sufficiently saturated model $\M\models T$. If its domain is a definable proper subset of the tuple space, conjoin membership of both tuples in that subset, so that the resulting relation is irreflexive and transitive on the entire tuple space. By Ramsey's theorem and compactness, choose a $\bar c$-indiscernible sequence $(\bar a_i)_{i<\omega}$ of tuples such that
\begin{equation}\label{chain}
 \M\models\rho(\bar a_i,\bar a_j;\bar c)\qquad(i<j).
\end{equation}
An order with a descending chain may first be replaced by its reverse. By Corollary~\ref{QEc}, fix a quantifier-free formula $\theta(\bar x,\bar y;\bar z)$ equivalent modulo $T$ to $\rho$, and choose $N\geq1$ such that $\theta$ uses only symbols in $L_N$.

Apply Lemma~\ref{common-coordinates} to obtain the common base $C$ and the pairwise disjoint blocks $A_i$. If $A_0=\varnothing$, all positions are constant, so $\bar a_0=\bar a_1$. Then \eqref{chain} contradicts irreflexivity immediately. Hence we may assume the blocks are nonempty. Enumerate each $A_i$ by the first occurrences of its nonconstant entries in $\bar a_i$, so the enumerations correspond.

Use the finite substructure $C\cup A_0\cup A_1$ of $\M$ as the input to Lemma~\ref{end} with $m=N+1$. In the output, let $\bar t_i$ denote the tuple with the coordinate pattern of $\bar a_0$ obtained by using $B_i$ for the nonconstant positions and the original labels in $C$ for the constant positions. Include the parameter tuple with its labels in $C$. By universality (U), embed the whole finite output into $M$ and hence into a model of $T$; write $\bar t_i$ and $\bar c'$ for the images of the designated tuples and parameter labels. There is no need to embed over the original parameters: the copy of $\bar c$ has the same full quantifier-free type, hence by quantifier elimination the same complete type as $\bar c$. Let $G(\bar z)$ be the formula in \eqref{good-parameters} of Section~1, formed for the present $\rho$. Since $\M\models G(\bar c)$ and $\bar c,\bar c'$ have the same complete type, $M\models G(\bar c')$. Thus $\rho(-,-;\bar c')$ is irreflexive and transitive.

The contradiction now follows in three steps.
\begin{enumerate}
\item \emph{Consecutive pairs.} The isometry of each consecutive piece with $C\cup A_0\cup A_1$ respects the enumerations of both blocks. Since $\bar a_0$ and $\bar a_1$ have identical coordinate patterns (including repetitions and constant entries), it follows after embedding into $M$ that
\[
 \qftp_L(\bar t_i,\bar t_{i+1},\bar c')=\qftp_L(\bar a_0,\bar a_1,\bar c).
\]
By Corollary~\ref{QEc} and \eqref{chain},
\[
 \rho(\bar t_i,\bar t_{i+1};\bar c')\qquad(0\leq i<m).
\]
\item \emph{Forward endpoints.} Transitivity gives $\rho(\bar t_0,\bar t_m;\bar c')$.
\item \emph{Reverse endpoints.} The endpoint swap $\sigma$ of Lemma~\ref{end}, transported to the embedded endpoint substructure of $M$, sends $\bar t_0$ to $\bar t_m$ and $\bar t_m$ to $\bar t_0$ coordinatewise and fixes $\bar c'$ pointwise. Since $\theta$ is quantifier-free in $L_N$,
\[
 \theta(\bar t_0,\bar t_m;\bar c')
 \quad\Longleftrightarrow\quad
 \theta(\bar t_m,\bar t_0;\bar c').
\]
Hence $\rho(\bar t_m,\bar t_0;\bar c')$ also holds. Together with Step~2, transitivity gives $\rho(\bar t_0,\bar t_0;\bar c')$, contradicting irreflexivity.
\end{enumerate}
Thus no such definable strict partial order exists. The proof treats arbitrary finite tuples and arbitrary finite parameter sets, and establishes $\NSOP$.
\end{proof}

\section{A single binary relation suffices}
We verify the identity $R_n=(R_1)^n$ recorded by Adler \cite[slide 15]{Adler}, and then show that the resulting single-relation reduct does not eliminate quantifiers.

\begin{lemma}\label{path}
For every $n\geq1$, $T$ satisfies
\[
 R_n(x,y)\ \longleftrightarrow\ \exists z_1\cdots z_{n-1}\,
 \bigwedge_{i=0}^{n-1} R_1(z_i,z_{i+1}),
 \qquad z_0=x,\ z_n=y.
\]
For $n=1$ the right-hand side is just $R_1(x,y)$.
\end{lemma}
\begin{proof}
The backward implication is weighted transitivity. For the forward implication it is enough to work in $M$. Given $R_n(a,b)$, start with the induced two-point space $\{a,b\}$ and add $n-1$ fresh vertices forming a directed path of $n$ edges of weight one from $a$ to $b$, retaining the old edge of weight $d(a,b)\leq n$. For $n=1$ nothing is added. The resulting graph is acyclic, and its shortest-path distance on the old pair remains unchanged: the only additional route from $a$ to $b$ has weight $n$, and no route from $b$ to $a$ exists. The shortest-path distance defines a member of $\K$. Embed it into $M$ fixing $a,b$ by the finite-extension property (E). Every unit edge has shortest-path distance exactly one, because all edge weights are positive integers and its endpoints are distinct. Thus these edges satisfy $R_1$ in the extension and give the required path in $M$. The equivalence is a first-order sentence for each $n$, and therefore belongs to $T$.
\end{proof}

Let $T_1=\operatorname{Th}(M\upharpoonright\{R_1\})$. Lemma~\ref{path} expresses all other predicates explicitly in terms of $R_1$; thus $T$ is a definitional expansion of $T_1$. In particular $T_1$ is $\NSOP$ (a witness in the reduct would be a witness in the expansion), and $R_1$ still witnesses $\FFSOP$.

However, $T_1$ does not eliminate quantifiers. Indeed, choose distinct $a,b$ with $d(a,b)=2$, $d(b,a)=\infty$, and distinct $a',b'$ with both directed distances infinite. Such pairs exist in $M$ by universality (U). They have the same quantifier-free type in $\{R_1\}$: neither direction satisfies $R_1$ in either pair. But the formula $\exists z\,(R_1(x,z)\land R_1(z,y))$ distinguishes them by Lemma~\ref{path}. Thus quantifier elimination in Corollary~\ref{QEc} is a property of the expanded language $L$, not of the single-relation reduct. This completes the proof of Theorem~\ref{main}. \qed

\begin{remark}
In a monster model $\M$ of $T$, let $P$ be the transitive closure of $R_1$. By Lemma~\ref{path},
\[
 P(x,y)\quad\Longleftrightarrow\quad \bigvee_{n\geq1}R_n(x,y).
\]
The relation $P$ is a strict partial order with infinite chains. It is ind-definable (a countable union of definable relations), not definable and not type-definable, even over a small set of parameters.

To see the last assertion, suppose that a partial type $\pi(x,y)$ over a small set of parameters defines $P$ in $\M$. Then $\pi(x,y)\cup\{\neg R_n(x,y):n\geq1\}$ has no realization. By saturation and compactness, finitely many of the negative formulas already suffice to make this partial type inconsistent. Since $R_n\subseteq R_{n+1}$, there is some $N$ with $P\subseteq R_N$. As $R_N\subseteq P$, we would have $P=R_N$. But by universality (U), a pair of directed distance $N+1$ exists in $M$, and the corresponding existential sentence holds in $\M$. This pair lies in $P\setminus R_N$, a contradiction.

The distinction between the ind-definable transitive closure and a definable order illustrates the separation proved here. In fact $P$ itself is not type-definable, but this does not rule out other partial types witnessing POP (possibly in infinitely many variables). The absence of POP for Adler's example follows from the two statements concerning POP and elimination of hyperimaginaries announced in \cite[slides 14--16]{Adler}; it is not established by the direct NSOP proof in this note.

For comparison, no finite-stage relation $R_N$ is transitive: by universality (U), the three-point space with successive forward distances $N,N$, endpoint distance $2N$, and infinite backward distances embeds into $M$.
\end{remark}

\section*{Use of AI Tools}
This note was developed through an extended interaction between the author and ChatGPT (OpenAI). The AI tool played a substantial role in the literature search, the reconstruction of Adler's example, the development of the mathematical arguments, and the drafting and revision of the manuscript. The author takes full responsibility for the accuracy, attribution, and correctness of its contents.

\end{document}